\documentclass[reqno,12pt]{amsart}

\usepackage{amsfonts,amsthm,amsmath,amssymb,amscd,mathrsfs,graphicx,xcolor,subfig,tikz}
\usepackage[capitalize]{cleveref}
\usepackage{graphics}
\usepackage{indentfirst}
\usepackage{cite}
\usepackage{bm, enumerate,xcolor}
\usepackage[dvips]{epsfig}
\usepackage{latexsym}
\usepackage{float}
\numberwithin{equation}{section}
\numberwithin{figure}{section}

\newtheorem{mthm}{Theorem}[section]
\newtheorem{rem}{Remark}[section]
\newtheorem{definition}{Definition}[section]
\newtheorem{lemma}{Lemma}[section]

\def\be{\begin{eqnarray}}
	\def\ee{\end{eqnarray}}
\def\ba{\begin{aligned}}
	\def\ea{\end{aligned}}
\def\bay{\begin{array}}
	\def\eay{\end{array}}
\def\bca{\begin{cases}}
	\def\eca{\end{cases}}

\def\bt{\begin{theorem}}
	\def\et{\end{theorem}}
\def\bc{\begin{corollary}}
	\def\ec{\end{corollary}}
\def\bl{\begin{lemma}}
	\def\el{\end{lemma}}
\def\bp{\begin{proposition}}
	\def\ep{\end{proposition}}
\def\br{\begin{remark}}
	\def\er{\end{remark}}
\def\bd{\begin{definition}}
	\def\ed{\end{definition}}
\def\bpf{\begin{proof}}
	\def\epf{\end{proof}}
\def\bex{\begin{example}}
	\def\eex{\end{example}}
\def\bq{\begin{question}}
	\def\eq{\end{question}}
\def\bas{\begin{assumption}}
	\def\eas{\end{assumption}}
\def\ber{\begin{exercise}}
	\def\eer{\end{exercise}}

\def\XXint#1#2#3{{\setbox0=\hbox{$#1{#2#3}{\int}$ }
		\vcenter{\hbox{$#2#3$ }}\kern-.6\wd0}}

\begin{document}

\title[Monotonicity of solutions for a system]{Monotonicity of solutions for a system involving the fractional Laplacian and gradient terms}

\author{Yingshu L\"{u}
${^1}$,   Ran Zhuo
${^2}$}
	\thanks{${^1}$ Mathematics and Science College, Shanghai Normal University, Shanghai, 200234, China. Email: yingshulv@shnu.edu.cn.}
\thanks{${^2}$  Corresponding author. Mathematics and Science College, Shanghai Normal University, Shanghai, 200234, China. Email: zhuoran1986@126.com.}

\date{}

\maketitle

\begin{abstract}
In this paper, we study the monotonicity of solutions for the system
\begin{equation*}
(-\Delta)^s u_i=f_i(x,\mathbf{u},\nabla u_i),\quad x\in\mathcal{G},\quad i=1,\cdots,m,
\end{equation*}
where \(\mathbf{u}=(u_1,\cdots,u_m)\) and \(\mathcal{G}\) is a domain in \(\mathbb{R}^n\), bounded or unbounded, which is convex in the \(x_1\)-direction. Using the sliding method, we show that the solutions \(u_i\) are monotone increasing with respect to \(x_1\) under suitable conditions on the nonlinear terms. Our approach is characterized by two features: we do not assume the solution to be bounded in the unbounded case, an assumption that is typically imposed, and we treat all components of the system simultaneously rather than by an iterative procedure which is usually required for systems. The results extend the applicability of the sliding method to a broader class of problems involving fractional operators.
\end{abstract}



\section{Introduction}
The fractional Laplacian is a fundamental operator in the study of anomalous diffusion, a phenomenon extensively observed in physics, chemistry and biology. It was introduced to characterize such diffusion processes and has since been widely used to model diverse physical phenomena, such as molecular dynamics, turbulence, water waves, and quasi-geostrophic flows \cite{CV,CM,C,TZ}. The operator also has a long history and various applications in probability and finance \cite{B1,AD}. In particular, it can be understood as the infinitesimal generator of stable  L\'{e}vy  processes. One can consider it as a natural counterpart of the classical Laplacian, which is related to ordinary diffusion and appears in differential equations describing many physical phenomena.

In comparison with the Laplacian, the fractional Laplacian is non-local and does not act by pointwise differentiation while the former is a local operator. The fractional Laplacian can be defined by a global integration with respect to a singular kernel, taking the form
\begin{eqnarray*}
(-\Delta)^su(x)=C_{n,s}P.V.\int_{\mathbf{R}^{n}}\frac{u(x)-u(y)}{|x-y|^{n+2s}}dy,
\end{eqnarray*}
where $s$ is any real number between 0 and 1, and \emph{P.V.} stands for
the Cauchy principal value. For $(-\Delta)^s u$ to be well-defined, we require $u\in C_{\text{loc}}^{1,1}\cap {\mathcal{L}}_{2s}$, where
\begin{eqnarray*}
{\mathcal{L}}_{2s}=\{u: {{\mathbb{R}}^n}\rightarrow
{\mathbb{R}}\mid \int_{{{\mathbb{R}}^n}}\frac{|u(x)|}{1+|x|^{n+2s}}dx<\infty\}.
\end{eqnarray*}

This paper is concerned with the monotonicity of the solutions to the following system involving the fractional Laplacian:
\begin{equation}\label{0.1}
\left\{\begin{array}{l} (-\Delta)^s u_i=f_i(x,\mathbf{u},\nabla u_i), \;\; x \in \mathcal{G}, \;\; i=1,\cdots,m, \\
u_i=\varphi_i, \;\; x \in \mathbb{R}^n\setminus \mathcal{G},
\end{array}
\right. 
\end{equation}
where \(\mathbf{u}=(u_1,\cdots,u_m)\) and \(\mathcal{G}\) denotes either a bounded domain \(K\) or an unbounded domain \(\Omega\). The nonlinearity $f_i(x,{\bf u}, {\bf p}^i): \mathcal{G}\times \mathbb{R}^m \times \mathbb{R}^n \to \mathbb{R}$, with ${\bf p}^i=(p_1^i,p_2^i,\cdots,p_n^i)$, is assumed to satisfy the cooperative condition
\begin{equation}\label{0.01}
\frac{\partial f_i}{\partial u_k}(x,\mathbf{u}(x),\nabla u_i(x))\geq 0, \quad k\neq i.
\end{equation}

In the classical case $s=1$ and $m=1$, system \eqref{0.1} reduces to the semilinear elliptic equation
\begin{equation*}
-\Delta u=f(x,u,\nabla u).
\end{equation*}
For this class of equations, Berestycki and Nirenberg \cite{BN1} developed the sliding method in a finite cylinder and established the monotonicity of solutions under suitable assumptions on $f$. This result was extended to an infinite cylinder in \cite{BN2}. Later, in \cite{BN3}, Berestycki and Nirenberg presented the sliding method in a more general form, based on a maximum principle in narrow domains, and extended the results to fully nonlinear elliptic equations in bounded convex domains. The key idea of the method is to compare the solution with its translations and slide the domain until a critical position is reached. 
The sliding method was further applied by Berestycki, Caffarelli and Nirenberg \cite{BCN} to the semilinear equation $-\Delta u=f(u)$ in domains \(\Omega\subset\mathbb{R}^n\) bounded by a Lipschitz graph, where they proved the monotonicity of positive bounded solutions. The sliding method has also been developed and applied in other settings, see \cite{BCN1, CMS, FS, FS1} and references therein.

For the fractional Laplacian \((-\Delta)^s\) with \(0<s<1\), Wu and Chen \cite{WC1} developed the sliding method for the fractional semilinear equation
\begin{equation*}
(-\Delta)^s u+f(u)=0
\end{equation*}
and established the monotonicity of solutions in both bounded convex domains and the whole space. This method was further extended to the fractional $p$-Laplacian in \cite{WC2}.
Wang \cite{wang,wang1} considered the fractional Laplacian equation \((-\Delta)^s u=f(x,u,\nabla u)\) and the fractional \(p\)-Laplacian equation \((-\Delta)_p^s u=f(x,u,\nabla u)\), and established the monotonicity and uniqueness of solutions by the sliding method. The sliding method has been further developed and applied to various nonlocal problems. Ma and Zhang \cite{mz} used the method to establish the monotonicity for fractional \(p\)-Laplacian systems in unbounded Lipschitz domains. Chen, Bao and Li \cite{cbl} applied the sliding method to the nonlocal Monge-Amp\`ere operator, and Feng, Zhang and Zhang \cite{fzz} studied a nonlocal Monge-Amp\`ere system using the same approach. More general operators have also been treated, including  fully nonlinear fractional order equations with a gradient term \cite{ZMW},  pseudo-relativistic Schr\"odinger operators \cite{DQW},  and tempered fractional operators \cite{GP}. Recently, in our previous work\cite{ZL}, we investigated the monotonicity of solutions for the following coupled system: 
\begin{equation}
\left\{\begin{array}{l} (-\Delta)^s u=f(u,v),  \\
(-\Delta)^s v=g(u,v), 
\end{array}
\right. 
\end{equation}
in both bounded and unbounded domains. By employing the sliding method and developing a new iteration method for  systems, we established the monotonicity of solutions in the $x_n$ variable. Other qualitative properties, such as symmetry, have also been studied for fractional equations with gradient terms, see \cite{Ch}, \cite{C-H-L}, \cite{WX} and references therein. 

In previous works on the sliding method in unbounded domains, the solutions are usually assumed to be bounded. It is therefore natural to ask whether this assumption can be removed. We address this problem in this paper. We consider system \eqref{0.1} in both bounded and unbounded domains and establish the monotonicity of solutions, without requiring the solution to be bounded in the unbounded case. Our approach is based on the sliding method, with some modifications to overcome the difficulties caused by the unboundedness of solutions. Furthermore, to deal with the coupled system, we treat all components simultaneously rather than by an iterative procedure. This approach avoids the iteration procedure previously adopted in \cite{ZL} for such systems.

For system \eqref{0.1}, the intrinsically nonlocal nature of the fractional Laplacian operator requires specifying the values of the functions $\varphi_i$ $(1\leq i\leq m)$ outside the domain $\mathcal{G}$. To ensure that the problem is well-posed and, more importantly, to establish the monotonicity of the solution in the domain, we impose the following monotonicity hypothesis on the behavior of $\varphi_i$ in $\mathbb{R}^n\setminus \mathcal{G}$ (exterior monotonicity condition): for any interior points $x=(x_1, x')\in \mathcal{G}$  and any collection of collinear exterior points $y=(y_1, x')$, $\tilde{y}=(\tilde{y}_1, x')$, $z=(z_1,x')$, $\tilde{z}=(\tilde{z}_1,x')\in \mathbb{R}^n\setminus \mathcal{G}$ lying on a line parallel to the $x_1$ axis and satisfying
$$y_1<\tilde{y}_1<x_1<z_1<\tilde{z}_1,$$
the function $\varphi_i$ is prescribed to satisfy the following inequalities:
 \begin{eqnarray}\label{monotonicity1}
  \varphi_i(y)<\varphi_i(\tilde{y})<u_i(x)<\varphi_i(z)<\varphi_i(\tilde{z}).
  \end{eqnarray}
We also impose the following two conditions on the nonlinear terms $f_i$. For each $i\in \{1,2,\cdots,m\}$, with ${\bf u}=(u_1,u_2,\cdots,u_m)$ and ${\bf p}^i=(p_1^i,p_2^i,\cdots,p_n^i)$, the function $f_i(x,{\bf u}, {\bf p}^i): \mathcal{G}\times \mathbb{R}^m \times \mathbb{R}^n \to \mathbb{R}$ satisfies
\begin{eqnarray}\label{f1}
\partial_{x_1}f_i(x,{\bf{u}},{\bf p}^i)\geq 0,
\end{eqnarray}
and there exists a constant $C>0$ such that for any $j=1,\cdots,m$ and any $u_j$, $\tilde{u}_j\in \mathbb{R}$,
\begin{eqnarray}\label{f2}
\frac{|f_i(x,u_1,u_2, \cdots, u_j,\cdots,u_{m-1},u_m,{\bf p}^i)-f_i(x,u_1,u_2, \cdots, \tilde{u}_j,\cdots,u_{m-1},u_m,{\bf p}^i)|}{|u_j-\tilde{u}_j|}\leq C.\\ \nonumber
 \end{eqnarray}

We establish the monotonicity of solutions in both bounded and unbounded domains. The first result concerns the case of a bounded domain \(K\).
\begin{mthm}\label{thm1}
Let $K$ be a bounded domain in ${{\mathbb{R}^n}}$ which is convex in the $x_1$ direction. For each $i=1,\cdots,m$, suppose that $u_i\in C_{loc}^{1,1}(K)\cap {\mathcal{L}}_{2s}\cap C(\bar{K})$ is a solution to (\ref{0.1}) satisfying the exterior monotonicity condition \eqref{monotonicity1}, and the nonlinearities $f_i$ satisfy assumptions (\ref{0.01}), (\ref{f1}) and (\ref{f2}). Then each $u_i$ is strictly increasing with respect to $x_1$ in $K$.
\end{mthm}

The second result concerns the case of an unbounded domain \(\Omega\).
\begin{mthm}\label{thm2}
Let $\Omega=\{(x_1,x')|\ 0<x_1< Q, \ x'\in \mathbb{R}^{n-1}\}$ be an unbounded domain in ${{\mathbb{R}^n}}$, where $Q$ is a given positive constant. For each $i=1,2,\cdots,m$, let $u_i\in C^{1,1}({\mathbb{R}^n})\cap {\mathcal{L}}_{2s}$ be  a solution of (\ref{0.1}) in $\Omega$ which is uniformly continuous with respect to $x_1$, independently of the other variables $x_2,x_3,\cdots,x_n$. Assume that each $u_i$ satisfies the exterior monotonicity condition \eqref{monotonicity1} and the asymptotic condition
 \begin{eqnarray}\label{monotonicity3.2}
 \liminf_{x' \to \infty }(\varphi_i(Q,x')-\varphi_i(0,x'))>0,
 \end{eqnarray}
and that each nonlinearity $f_i$ satisfies assumptions (\ref{0.01}), (\ref{f1}), (\ref{f2}) with the additional requirement that $f_i$ is uniformly continuous in its last $n$ variables. Then each $u_i$ is strictly increasing with respect to $x_1$ in $\Omega$.
\end{mthm}

The proofs of both theorems are based on the sliding method, which compares the solution with its translations along the \(x_1\)-direction. The sliding method consists of two steps, and we encounter two main difficulties.

In Step 1, the domain $\mathcal G$ is shifted to a position $\mathcal G^\tau$ such that $\mathcal G\cap\mathcal G^\tau$ is narrow in the $x_1-$direction, and we consider the difference functions between the translated solutions and the original solutions on $\mathcal G\cap\mathcal G^\tau$. In conventional proofs for systems, an iterative method is typically employed: to reach a contradiction, one assumes that some difference function is negative, then one can use an established technique involving auxiliary functions adapted to the narrow geometry of the domain, which helps localize the problem to a bounded region. Eventually one can iteratively show that all the other difference functions must be negative, which together with nonlocal estimates and narrowness of $\mathcal G\cap\mathcal G^\tau$ leads to a contradiction. This conventional process is often technically involved. Here we propose a more direct and unified approach: for each difference function $w(x)$ which has a negative infimum, we explicitly construct an auxiliary function $W(x)$. We then compare all the minima of these auxilliary functions and derive a contradiction. This allows us to treat all difference functions simultaneously, avoiding the technicalities of the iterative process and simplifying the argument considerably.

In Step 2, we define the critical position $\tau_0$ as the smallest translation parameter for which the nonnegativity of the difference functions holds on $\mathcal G\cap\mathcal G^\tau$, and then prove that $\tau_0$ must be zero.  If $\tau_0>0$, we first apply a contradiction argument showing that the difference functions would be strictly positive everywhere for the translation $\tau_0$. For an unbounded domain, a key innovation in this part of the proof lies in the derivation of a contradiction  through asymptotic analysis at infinity, avoiding the use of the Arzel\`a–Ascoli theorem which traditionally requires both the boundedness and the equicontinuity of solutions. Here, since the solution is not assumed to be bounded, this compactness argument is not available. We instead examine the limiting behaviors of the translated difference functions along a minimizing sequence and use a refined estimate of the integral representation of the fractional Laplacian to derive a contradiction.  This method not only simplifies the proof but also extends the applicability of the sliding method to a broader class of problems involving fractional operators.

\begin{rem}
Under the conditions of Theorems \ref{thm1} and \ref{thm2}, the uniqueness of solutions to \eqref{0.1} follows directly from the sliding method for systems involving the fractional Laplacian with nonlinear terms \(f_i(x,\mathbf{u},\nabla u_i)\), \(i=1,\cdots,m\).
\end{rem}
This paper is organized as follows. In Section 2, we establish the monotonicity of solutions in the bounded domain. Section 3 is devoted to the monotonicity of solutions in the unbounded domain.

\section{Monotonicity of solutions for system in a bounded domain}
In this section, we study the monotonicity of solutions for system involving the fractional Laplacian \eqref{0.1} in a bounded domain $K$. For $\tau \geq 0$ and $i\in\{1,2,\cdots,m\}$, denote
\begin{equation*}
u_i^{\tau}(x)=u_i(x^{\tau})=u_i(x_1+\tau, x'), \ \ \ K^{\tau}=K-\tau e_1 \ \mbox{with} \ e_1=(1,0,\cdots,0),    
\end{equation*}
and
\begin{equation}\label{difference}
U_i^{\tau}(x)=u_i^{\tau}(x)-u_i(x) \ \ \text{for any } \ x\in D^{\tau}, 
\end{equation}
where $D^{\tau}=K^{\tau}\cap K$. The key point is to establish some estimates of $(-\Delta)^sU_{i}^{\tau}(x)$ at the minimum point of $U_{i}^{\tau}(x)$ for all $i=1,2,\cdots,m$, which enables us to use the sliding method for system~\eqref{0.1} where the nonlinear functions include gradient terms.

\subsection{Preliminaries}
 First, we derive an estimate for $(-\Delta)^sU_{i}^{\tau}(x)$ at the minimum point of $U_{i}^{\tau}(x)$, $i=1,2,\cdots,m$.
 
\begin{lemma}\label{l1}
Let $d_1$ be the width of $D^{\tau}$ in $x_1-$direction, and assume that $d_1$ is sufficiently small. Suppose that there exist $i_0\in \{1,2,\cdots,m\}$ and $x_0\in D^{\tau}$ such that
\begin{eqnarray}\label{minb}
U_{i_0}^{\tau}(x_0)=\min_{\mbox{\tiny$\begin{array}{c}
x\in {D^{\tau}}\\
1\leq i \leq m\end{array}$}}U_i^{\tau}(x)<0,
\end{eqnarray}
and $U_{i_0}^{\tau}(x)$ is nonnegative in $\mathbb{R}^n\setminus D^{\tau}$. Then one has
 \begin{eqnarray}
(-\Delta)^sU_{i_0}^{\tau}(x_0) \leq \frac{CU_{i_0}^{\tau}(x_0)}{d_1^{2s}},
\end{eqnarray}
where $C$ is a positive constant depending on $n$ and $s$. 
\end{lemma}
\begin{proof}
It follows from the definition of the fractional Laplacian and  \eqref{minb} that
\begin{eqnarray}\label{1.1.1.1}
&&\!\!\!\!\!\!\!\!\!\!\!\!\!\!\!\!\!\!\!\!\!\!\!\!\!\!\!\!\!\!\!\!\!\!\!\!(-\Delta)^sU_{i_0}^{\tau}(x_0)\\ \nonumber
&&\!\!\!\!\!\!\!\!\!\!\!\!\!\!\!\!\!\!\!\!\!\!\!\!\!\!\!\!\!\!\!\!\!\!\!\!\!\!\!=C_{n,s}P.V.\int_{\mathbb{R}^n}\frac{U_{i_0}^{\tau}(x_0)-U_{i_0}^{\tau}(y)}{|x_0-y|^{n+2s}}dy\\ \nonumber
&&\!\!\!\!\!\!\!\!\!\!\!\!\!\!\!\!\!\!\!\!\!\!\!\!\!\!\!\!\!\!\!\!\!\!\!\!\!\!\!\!=C_{n,s}P.V.\left(\int_{D^{\tau}}\frac{U_{i_0}^{\tau}(x_0)-U_{i_0}^{\tau}(y)}{|x_0-y|^{n+2s}}dy+\int_{\mathbb{R}^n\setminus D^{\tau}}\frac{U_{i_0}^{\tau}(x_0)-U_{i_0}^{\tau}(y)}{|x_0-y|^{n+2s}}dy\right)\\ \nonumber
&&\!\!\!\!\!\!\!\!\!\!\!\!\!\!\!\!\!\!\!\!\!\!\!\!\!\!\!\!\!\!\!\!\!\!\!\!\!\!\!\!\!\leq C_{n,s} \int_{\mathbb{R}^n\setminus D^{\tau}}\frac{U_{i_0}^{\tau}(x_0)-U_{i_0}^{\tau}(y)}{|x_0-y|^{n+2s}}dy\\ \nonumber
&&\!\!\!\!\!\!\!\!\!\!\!\!\!\!\!\!\!\!\!\!\!\!\!\!\!\!\!\!\!\!\!\!\!\!\!\!\!\!\!\!\leq C_{n,s} \int_{\mathbb{R}^n\setminus D^{\tau}}\frac{U_{i_0}^{\tau}(x_0)}{|x_0-y|^{n+2s}}dy, \nonumber
\end{eqnarray}
where we have used the nonnegativity of  $U_{i_0}^{\tau}(x)$ in $\mathbb{R}^n\setminus D^{\tau}$.  Let 
$$H=\{y \ | \ d_1<y_1-(x_0)_1<1,\ |y'-x'_0|<1\}.$$
For convenience, we denote $\alpha=y_1-(x_0)_1$ and $\beta=|y'-x'_0|$. Then
\begin{eqnarray}\label{1.2}
\int_{\mathbb{R}^n\setminus D^{\tau}}\frac{1}{|x_0-y|^{n+2s}}dy &\geq& \int_{H}\frac{1}{|x_0-y|^{n+2s}}dy\\ \nonumber
                                              &=& \int_{d_1}^{1}\int_0^1 \frac{C(n){\beta}^{n-2}}{({\alpha}^2+{\beta}^2)^{\frac{n+2s}{2}}}d{\beta}d{\alpha}
                                                 \\ \nonumber
                                                &\geq& C(n,s)\int_{d_1}^1 \frac{1}{{\alpha}^{1+2s}}d{\alpha}\geq \frac{C(n,s)}{d_1^{2s}}.
\end{eqnarray}
This, together with \eqref{1.1.1.1}, yields 
\begin{eqnarray*}
(-\Delta)^sU_{i_0}^{\tau}(x_0) \leq \frac{CU_{i_0}^{\tau}(x_0)}{d_1^{2s}}.
\end{eqnarray*}
Hence the proof of the lemma is completed.

\end{proof}

Furthermore, we prove the following estimates of $(-\Delta)^sU_{i}^{\tau}(x)$ at the minimum point of $U_{i}^{\tau}(x)$, $i=1,2,\cdots,m$.

\begin{lemma}\label{l2}
Let $u_i\in C_{\text{loc}}^{1,1}(K)\cap {\mathcal{L}}_{2s}$ be a solution of system \eqref{0.1}, and let $U_i^{\tau}$ be defined in \eqref{difference}. Assume the nonlinearities $f_i$ satisfy \eqref{0.01}, \eqref{f1}, and \eqref{f2}, and that there exist $i_0\in \{1,2,\cdots,m\}$ and $x_0\in D^{\tau}$ such that
\begin{eqnarray}\label{min}
U_{i_0}^{\tau}(x_0)=\min_{\mbox{\tiny$\begin{array}{c}
x\in {D^{\tau}}\\
1\leq i \leq m\end{array}$}}U_i^{\tau}(x).
\end{eqnarray}
Then there exists an absolute constant $c$ such that
\begin{eqnarray}
(-\Delta)^sU_{i_0}^{\tau}(x_0) \geq {c}U_{i_0}^{\tau}(x_0).
\end{eqnarray}
\end{lemma}
\begin{proof}
Clearly, one has $\nabla _xU_{i_0}^{\tau}(x_0)=0$. It follows that 
\begin{eqnarray}\label{estimateub}
\nabla_x u_{i_0}^{\tau}(x_0)=\nabla_x u_{i_0}(x_0).
\end{eqnarray}

From (\ref{f1}) and (\ref{estimateub}), one can deduce that
\begin{eqnarray*}
 &&\!\!\!\!\!\!\!\!(-\Delta)^s U_{i_0}^{\tau}(x_0)\\ \nonumber
 &&\!\!\!\!\!\!\!\!\!\!\!\!=(-\Delta)^s u_{i_0}^{\tau}(x_0)-(-\Delta)^s u_{i_0}(x_0)\\ \nonumber
 &&\!\!\!\!\!\!\!\!\!\!\!\!=f_{i_0}(x_0^{\tau},u_1^{\tau}(x_0),\cdots,u_m^{\tau}(x_0),\nabla u_{i_0}^{\tau}(x_0))-f_{i_0}(x_0,u_1(x_0),\cdots,u_m(x_0),\nabla u_{i_0}(x_0)) \\ \nonumber
 &&\!\!\!\!\!\!\!\!\!\!\!\!=f_{i_0}(x_0^{\tau},u_1^{\tau}(x_0),u_2^{\tau}(x_0),\cdots,u_{i_0}^{\tau}(x_0),\cdots,u_m^{\tau}(x_0),\nabla u_{i_0}^{\tau}(x_0))\\ \nonumber
 &&\!\!\!-f_{i_0}(x_0,u_1^{\tau}(x_0),u_2^{\tau}(x_0),\cdots,u_{i_0}^{\tau}(x_0),\cdots,u_m^{\tau}(x_0),\nabla u_{i_0}^{\tau}(x_0))\\ \nonumber
    &&\!\!\!\!\!+f_{i_0}(x_0,u_1^{\tau}(x_0),u_2^{\tau}(x_0),\cdots,u_{i_0}^{\tau}(x_0),\cdots,u_m^{\tau}(x_0),\nabla u_{i_0}^{\tau}(x_0))\\ \nonumber
 &&\!\!\!-f_{i_0}(x_0,u_1(x_0),u_2^{\tau}(x_0),\cdots,u_{i_0}^{\tau}(x_0),\cdots,u_m^{\tau}(x_0),\nabla u_{i_0}^{\tau}(x_0)) \\ \nonumber
    &&\!\!\!\!\!+\cdots +\\ \nonumber
      &&\!\!\!\!\!+f_{i_0}(x_0,u_1(x_0),u_2(x_0),\cdots,u_{i_0}(x_0),\cdots,u_m^{\tau}(x_0),\nabla u_{i_0}^{\tau}(x_0))\\ \nonumber
    &&\!\!\!-f_{i_0}(x_0,u_1(x_0),u_2(x_0),\cdots,u_{i_0}(x_0),\cdots,u_m(x_0),\nabla u_{i_0}^{\tau}(x_0))\\ \nonumber
    &&\!\!\!\!\!+f_{i_0}(x_0,u_1(x_0),u_2(x_0),\cdots,u_{i_0}(x_0),\cdots,u_m(x_0),\nabla u_{i_0}^{\tau}(x_0))\\ \nonumber
    &&\!\!\!-f_{i_0}(x_0,u_1(x_0),u_2(x_0),\cdots,u_{i_0}(x_0),\cdots,u_m(x_0),\nabla u_{i_0}(x_0))\\ \nonumber
 &&\!\!\!\!\!\!\!\!\!\!\!\!\!\geq c_1(x_0)U_1^{\tau}(x_0)+c_2(x_0)U_2^{\tau}(x_0)+\cdots+c_{i_0}(x_0)U_{i_0}^{\tau}(x_0)+\cdots+c_m(x_0)U_m^{\tau}(x_0), \nonumber
\end{eqnarray*}
where
\begin{eqnarray}\label{c}
\!\!c_j(x_0)\!=\!\frac{f_{i_0}(x_0,u_1,\!\cdots\!,u_{j-1},u_j^{\tau},u_{j+1}^{\tau},\! \cdots \!, u_m^{\tau},\nabla u_{i_0}^{\tau})\!-\!f_{i_0}(x_0,u_1,\!\cdots \!,u_{j-1},u_j,u_{j+1}^{\tau},\!\cdots\!,u_m^{\tau},\nabla u_{i_0}^{\tau})}{u_j^{\tau}(x_0)-u_j(x_0)}
\end{eqnarray}
with $j=1,2,\cdots,m$. Note that $c_j(x)$, $j=1,2,\cdots,m$ are uniformly bounded. It follows from \eqref{0.01} that $c_j(x_0)\geq 0$ for $j\neq i_0$. Thus, one has
\begin{eqnarray*}\label{1.1}
(-\Delta)^sU_{i_0}^{\tau}(x_0)
&&\geq \sum_{j=1,j\neq i_0}^{m}c_j(x_0)U_j^{\tau}(x_0)+c_{i_0}(x_0)U_{i_0}^{\tau}(x_0)
\\ \nonumber
&&\geq \sum_{j=1}^m c_j(x_0)U_{i_0}^{\tau}(x_0)\geq cU_{i_0}^{\tau}(x_0).
\end{eqnarray*}
This completes the proof of the lemma.

\end{proof}
\subsection{Monotonicity of solutions}
We now establish the monotonicity of solutions to problem \eqref{0.1} in a bounded domain.

For convenience, we state Theorem 1.1 again here.
\begin{mthm}
Let $K$ be a bounded domain in ${{\mathbb{R}^n}}$ that is convex in the $x_1$ direction. For each $i=1,\cdots,m$, suppose $u_i\in C_{\text{loc}}^{1,1}(K)\cap {\mathcal{L}}_{2s}\cap C(\bar{K})$ is a solution to (\ref{0.1}) and satisfies the exterior monotonicity condition \eqref{monotonicity1}, where the nonlinearities $f_i$ satisfy assumptions (\ref{0.01}), (\ref{f1}) and (\ref{f2}). Then each $u_i$ is strictly increasing with respect to $x_1$ in $K$.
\end{mthm}
\begin{proof}
The proof is divided into three steps.

{\it{Step 1. Set up.}} 
Denote 
\begin{eqnarray*}
\tilde{\tau}=\sup\{{\tau}|\ {\tau} >0, D^{\tau}\neq {\emptyset}\}.
\end{eqnarray*}

We claim that $U_i^{\tau}(x)\geq 0$ $(i=1,2,\cdots,m)$ in $D^{\tau}$ for $\tau$ sufficiently close to $\tilde{\tau}$, and prove this property by the contradiction argument. Let $\tau<\tilde{\tau}$ sufficiently close to $\tilde{\tau}$, and suppose that
\begin{equation*}
c_{\tau}:=\inf_{\mbox{\tiny$\begin{array}{c}
x\in \overline{D^{\tau}}\\
1\leq i \leq m\end{array}$}}U_i^{\tau}(x)<0.
\end{equation*}
It follows from (\ref{monotonicity1}) and $u_i({x})\in C({\bar K})$ that $c_{\tau}$ is attainable for some $i_0\in \{1,2,\cdots,m\}$ and $x_0\in {D^{\tau}}$.
Thus, applying the argument in Lemma \ref{l1} and Lemma \ref{l2}, one has
\begin{eqnarray*}
(c-\frac{C}{d_1^{2s}})U_{i_0}^{\tau}(x_0)\leq 0,
\end{eqnarray*}
where $d_1$ is the width of $D^{\tau}$ in $x_1-$direction. On the other hand, one sees that $d_1$ is sufficiently small. This leads to a contradiction which implies the claim is true.

Define
\begin{eqnarray*}
\tau_0=\mbox{inf} \ \{\tau>0 \ | \ U_{i}^{\mu}(x)\geq 0, x\in D^{\mu}, \ \tau<\mu<\tilde{\tau}, i=1,2,\cdots,m\}.
\end{eqnarray*}
Clearly, it holds that $0\leq \tau_0<\tilde{\tau}$ and $U_{i}^{\tau_0}(x)\geq 0$ in $D^{\tau_0}$, $i=1,2,\cdots,m$.\\

{\it{Step 2. Proof for $\tau_0=0.$}} Suppose that $\tau_0>0$, we first show that for any $x\in D^{\tau_0}$, one has
\begin{eqnarray}\label{str1}
U_i^{\tau_0}(x)>0 ,  \ i=1,2,\cdots,m.
\end{eqnarray}
If \eqref{str1} fails, by the exterior monotonicity condition, there exist $i_1\in \{1,2,\cdots,m\}$ and $x_1\in {D^{\tau_0}}$ such that 
\begin{equation*}
U_{i_1}^{\tau_0}(x_1)=\min_{\mbox{\tiny$\begin{array}{c}
x\in \overline{D^{{\tau}_0}}\\
1\leq i \leq m\end{array}$}}U_i^{\tau_0}(x)=0.    
\end{equation*}
It follows from Lemma \ref{l2} that
\begin{eqnarray} \label{1.3}
(-\Delta)^s U_{i_1}^{\tau_0}(x_1)\geq cU_{i_1}^{\tau_0}(x_1)=0.
\end{eqnarray}

On the other hand, a direct calculation shows that 
\begin{eqnarray}\label{1.4}
(-\Delta)^sU_{i_1}^{\tau_0}(x_1)&=&C_{n,s}P.V.\int_{\mathbb{R}^n}\frac{U_{i_1}^{\tau_0}(x_1)-U_{i_1}^{\tau_0}(y)}{|x_1-y|^{n+2s}}dy\\ \nonumber
&=&C_{n,s}P.V.\int_{\mathbb{R}^n}\frac{-U_{i_1}^{\tau_0}(y)}{|x_1-y|^{n+2s}}dy<0,
\end{eqnarray}
where we have used (\ref{monotonicity1}) and the fact that $U_{i_1}^{{\tau}_0}(x)\geq 0$ in $D^{{\tau}_0}$. This leads to a contradiction with (\ref{1.3}). Thus, \eqref{str1} holds. Therefore, there exists a constant $C$ such that 
\begin{eqnarray*}
U_{i}^{{\tau}_0}(x)\geq C>0 \  \ \mbox{in} \  G,
\end{eqnarray*}
where $G \subset D^{{\tau}_0}$ is a closed set satisfying that $D^{{\tau}_0}\subset G+B_{\rho}(0)$ for some sufficiently small $\rho$. From the continuity of $U_i^{\tau}(x)$ with respect to $\tau$, there exists $\epsilon>0$ such that for any $\tau\in(\tau_0-\epsilon, \tau_0)$, one has
\begin{eqnarray}\label{K}
U_i^{{\tau}}(x)\geq 0 \ \  \mbox{in}\ G.
\end{eqnarray}
It follows from (\ref{monotonicity1}) that $U_i^{{\tau}}(x)\geq 0 \ \mbox{in}\ \mathbb{R}^n \setminus D^{\tau}$. Thus, one has
\begin{eqnarray*}
\ \ \ \ U_{i}^{{\tau}}(x)\geq 0 \ \ \mbox{in}\ \mathbb{R}^n \setminus(\!D^{{\tau}}\!\setminus \!G) \ \ \text{  for any} \   \tau\in(\tau_0-\epsilon, \tau_0).
\end{eqnarray*}
Note that the width of $D^{{\tau}}\setminus G$ in $x_1$ direction is sufficiently small. Therefore, one has
\begin{eqnarray}\label{K1}
\ \ \ \ \ U_i^{{\tau}}(x) \geq 0 \ \ \mbox{in} \ D^{{\tau}}\setminus G \ \ \text{  for any} \  \tau\in(\tau_0-\epsilon, \tau_0).
\end{eqnarray}
The proof of \eqref{K1} is similar to that in Step 1. Combining \eqref{K} and \eqref{K1} yields 
\begin{eqnarray}\label{1.1.1}
\ \ \ \  \ \ U_i^{\tau}(x)\geq 0 \ \ \mbox{in} \ D^{{\tau}}\ \ \ \text{  for any} \  \tau\in(\tau_0-\epsilon, \tau_0).
\end{eqnarray}
This leads to a contradiction with the definition of $\tau_0$. Thus, one has $\tau_0=0$.\\

{\it{Step 3. The positivity of $U_i^{\tau}(x)$.}} In fact, one can further show that for any $\tau\in(0,\tilde{\tau})$, 
\begin{eqnarray}\label{positive}
\ \ \ U_i^{\tau}(x)> 0 \ \ \text{for any} \  x\in D^{\tau},  \ i=1,2,\cdots,m.
\end{eqnarray}
Suppose that \eqref{positive} is not true, then there exist $\bar{\tau}\in (0,\tilde{\tau})$, $\bar{x}\in D^{\bar{\tau}}$ and $i_2\in\{1,2,\cdots,m\}$ such that $U_{i_2}^{\bar{\tau}}(\bar{x})=0.$ Thus, one has
\begin{eqnarray*}
0=cU_{i_2}^{\bar\tau}(\bar{x})\leq(-\Delta)^s U_{i_2}^{\bar\tau}(\bar{x})=C_{n,s}P.V.\int_{\mathbb{R}^n}\frac{-U_{i_2}^{\bar\tau}(y)}{|\bar{x}-y|^{n+2s}}dy<0.
\end{eqnarray*}
This leads to a contradiction. Hence the proof of the theorem is completed.
\end{proof}
\vspace{0.5cm}

\section{Monotonicity of solutions for system in an unbounded domain}
In this section, we establish the monontonocity of solutions for system involving the fractional Laplacian \eqref{0.1} in an unbounded domain $\Omega$. For $\tau \geq 0$ and $i\in\{1,2,\cdots, m\}$, denote
\begin{eqnarray*}
u_i^{\tau}(x)=u_i(x^{\tau})=u_i(x_1+\tau, x'), \ \ {\Omega}^{\tau}=\Omega-\tau e_1 \ \mbox{with} \ e_1=(1,0,\cdots,0),
\end{eqnarray*}
and
\begin{eqnarray*}
\mathcal{U}_i^{\tau}(x)=u_i^{\tau}(x)-u_i(x) \ \ \text{for any} \ x\in\mathcal{D}^{\tau},
\end{eqnarray*}
where $\mathcal{D}^{\tau}={\Omega}^{\tau}\cap \Omega$. 
For the unbounded domain $\mathcal{D}^{\tau}$, one of the difficulty is that the minimum point of $\mathcal{U}_i^{\tau}(x)$ may not be attained, one needs to construct another function which is helpful to establish some estimate.

\subsection{Preliminaries}
Fix an arbitrary parameter $\tau\geq 0$. Under the exterior conditions \eqref{monotonicity1} and \eqref{monotonicity3.2}, define
$$
m_i^{\tau}:=\inf_{x\in \overline{\mathcal{D}^{\tau}}}\mathcal{U}_i^{\tau}(x), \ \ i=1,2,\cdots,m. 
$$
Let $J^\tau$ be the largest subset of $\{1,2,\cdots,m\}$ such that for any $j\in J^{\tau}$, one has
$m_j^{\tau}< 0$.  If $J^\tau$ is nonempty, it follows from (\ref{monotonicity1}) and (\ref{monotonicity3.2}) that for any $j\in J^{\tau}$, there exists a sequence $\{x^k_j\}\subset \mathcal{D}^{\tau}$ such that
\begin{eqnarray}\label{2.0.1}
\ \ \ \mathcal{U}_{j}^{\tau}(x^k_j)\rightarrow m_j^{\tau} \ \ \ \mbox{as}\ k\rightarrow \infty.
\end{eqnarray}

Define
\begin{equation}\label{zet}
\zeta(x)=\left\{\begin{array}{l}
e^{\frac{|x|^2}{|x|^2-1}}, \;\; \ \ |x|<1,\\
\ \ 0, \ \ \ \ \ \ \ \ |x|\geq 1.
\end{array}
\right.
\end{equation}
Clearly,  $\zeta(0)=\max\limits_{x\in \mathbb{R}^n}\zeta(x)=1$.

Let
\begin{eqnarray*}
\phi_k(x)=\zeta(\frac{x-x^k_j}{l_j}),\ \ \mbox{where}\ l_j=\mbox{dist}(x^k_j,\partial \mathcal{D}^{\tau}).
\end{eqnarray*}
Note that $l_j$ has a positive lower bound, as $u_j(x)$ is uniformly continuous with respect to $x_1$, independently of the other variables $x_2,x_3,\cdots,x_n$. It follows from (\ref{2.0.1}) that there exists a sequence $\{{\epsilon}^k_j \}$ satisfying ${\epsilon}^k_j \rightarrow 0$($k \rightarrow \infty $) such that
\begin{eqnarray}\label{2.1}
\mathcal{U}_{j}^{\tau}(x^k_j)-{\epsilon}^k_j\phi_k(x^k_j)<m_j^{\tau}.
\end{eqnarray}
Clearly, one has
\begin{eqnarray*}
\mathcal{U}_{j}^{\tau}(x^k_j)-{\epsilon}^k_j\phi_k(x^k_j)<\mathcal{U}_{j}^{\tau}(x)-{\epsilon}^k_j\phi_k(x) \ \ \text{for any} \ \ x\in \mathbb{R}^n \setminus B_{l_j}(x^k_j). 
\end{eqnarray*}

For any $k\in\mathbb N$, denote by
\begin{eqnarray}\label{W}
W_{j}^{\tau,k}(x)=\mathcal{U}_{j}^{\tau}(x)-{\epsilon}^k_j\phi_k(x).
\end{eqnarray}
Then there exists $\hat{x}^k_j\in B_{l_j}(x^k_j)$ such that
\begin{eqnarray}\label{min}
W_{j}^{\tau,k}(\hat{x}^k_j)=\min_{x\in {\mathbb{R}^n}}W_{j}^{\tau,k}(x).
\end{eqnarray}
Note that $W_{j}^{\tau,k}(\hat{x}^k_j)<0$. In the following, we establish some estimates of $(-\Delta)^sW_{j}^{\tau,k}(x)$ at the minimum point $\hat{x}^k_j$ of $W_{j}^{\tau,k}(x)$.

\begin{lemma}\label{l3}
Let $\tilde{d}_1$ be the width of $\mathcal{D}^{\tau}$ in $x_1$ direction, and assume that $\tilde{d}_1$ is sufficiently small. If \eqref{min} holds, then for any $j\in J^{\tau}$ and $k\in\mathbb N$, one has
 \begin{eqnarray}
(-\Delta)^sW_{j}^{\tau,k}(\hat{x}^k_j) \leq \frac{CW_{j}^{\tau,k}(\hat{x}^k_j)}{\tilde{d}_1^{2s}},
\end{eqnarray}
where $C$ is a positive constant depending on $n$ and $s$. 
\end{lemma}
\begin{proof}
It follows from the definition of the fractional Laplacian and \eqref{min} that
\begin{eqnarray}\label{2.2.2}
&&\!\!\!\!\!\!\!\!\!\!\!\!\!\!\!\!\!\!\!(-\Delta)^sW_{j}^{\tau,k}(\hat{x}^k_j)\\ \nonumber
&&\!\!\!\!\!\!\!\!\!\!\!\!\!\!\!\!\!\!\!=C_{n,s}P.V.\int_{\mathbb{R}^n}\frac{W_{j}^{\tau,k}(\hat{x}^k_j)-W_{j}^{\tau,k}(y)}{|\hat{x}^k_j-y|^{n+2s}}dy\\ \nonumber
&&\!\!\!\!\!\!\!\!\!\!\!\!\!\!\!\!\!\!\!=C_{n,s}P.V.\left(\int_{\mathcal{D}^{\tau}}\frac{W_{j}^{\tau,k}(\hat{x}^k_j)-W_{j}^{\tau,k}(y)}{|\hat{x}^k_j-y|^{n+2s}}dy+\int_{\mathbb{R}^n\setminus \mathcal{D}^{\tau}}\frac{W_{j}^{\tau,k}(\hat{x}^k_j)-W_{j}^{\tau,k}(y)}{|\hat{x}^k_j-y|^{n+2s}}dy\right)\\ \nonumber
&&\!\!\!\!\!\!\!\!\!\!\!\!\!\!\!\!\!\!\!\leq C_{n,s} \int_{\mathbb{R}^n\setminus \mathcal{D}^{\tau}}\frac{W_{j}^{\tau,k}(\hat{x}^k_j)-W_{j}^{\tau,k}(y)}{|\hat{x}^k_j-y|^{n+2s}}dy\\ \nonumber
&&\!\!\!\!\!\!\!\!\!\!\!\!\!\!\!\!\!\!\!\leq C_{n,s} \int_{\mathbb{R}^n\setminus \mathcal{D}^{\tau}}\frac{W_{j}^{\tau,k}(\hat{x}^k_j)}{|\hat{x}^k_j-y|^{n+2s}}dy,  \nonumber
\end{eqnarray}
where we have used the fact that $W_{j}^{\tau,k}(x)\geq 0$ in $\mathbb{R}^n\setminus \mathcal{D}^{\tau}$. Let 
$$\tilde{H}=\{y\in \mathbb{R}^n\setminus \mathcal{D}^{\tau}|\ \tilde{d}_1<y_1-(\hat{x}^k_j)_1<1,\ y'-({\hat{x}^k_j})' \in \mathbb{R}^{n-1}\}.$$

A direct calculation shows that
\begin{eqnarray}\label{2.2}
\int_{\mathbb{R}^n\setminus \mathcal{D}^{\tau}}\frac{1}{|\hat{x}^k_j-y|^{n+2s}}dy &\geq& \int_{\tilde{H}}\frac{1}{|\hat{x}^k_j-y|^{n+2s}}dy\\ \nonumber
                                               &=&\int_{\tilde{d}_1}^{1}\int_{\mathbb{R}^{n-1}} \frac{1}{(|y_1-(\hat{x}^k_j)_1|^2+|y'-(\hat{x}^k_j)'|^2)^{\frac{n+2s}{2}}}d{y'}d{y_1} \\ \nonumber
                                              &=& \int_{\tilde{d}_1}^{1}\int_{\mathbb{R}^{n-1}} \frac{{\gamma}^{n-1}}{({\gamma}^2+|\gamma \eta|^2)^{\frac{n+2s}{2}}}d{\eta}d{\gamma} \\ \nonumber
                                              &=&\int_{\tilde{d}_1}^{1}\frac{1}{{\gamma}^{2s+1}}d{\gamma}\int_{\mathbb{R}^{n-1}} \frac{1}{(1+|{\eta}|^2)^{\frac{n+2s}{2}}}d{\eta} \geq \frac{C(n,s)}{\tilde{d}_1^{2s}},
\end{eqnarray}
where $\gamma=y_1-(\hat{x}^k_j)_1$, $\eta=\frac{y'-({\hat{x}^k_j})'}{y_1-({\hat{x}^k_j})_1}$. Thus, one has
\begin{eqnarray*}
(-\Delta)^sW_{j}^{\tau,k}(\hat{x}^k_j) \leq \frac{CW_{j}^{\tau,k}(\hat{x}^k_j) }{\tilde{d}_1^{2s}}.
\end{eqnarray*}
This completes the proof of the lemma.
\end{proof}
\begin{lemma}\label{l4}
Let $u_i\in C_{\text{loc}}^{1,1}(\Omega)\cap {\mathcal{L}}_{2s}$ be a solution of system \eqref{0.1}. Assume that the nonlinearities $f_i$ satisfy \eqref{0.01}, \eqref{f1}, and \eqref{f2}, and that $f_i$ is uniformly continuous in its last $n$ variables. If \eqref{min} holds, then for any $j\in J^{\tau}$ and $k\in\mathbb N$, one has 
\begin{eqnarray}
(-\Delta)^sW_{j}^{\tau,k}(\hat{x}^k_j)\geq \sum_{i=1}^m c_i\mathcal{U}_i^{\tau}(\hat{x}^k_j)+o(1)
\end{eqnarray}
as $k \to \infty$, where $c_i$ is an absolute constant for each $i\in\{1,2,\cdots,m\}$.
\end{lemma}
\begin{proof}
It follows from \eqref{min} that $\nabla _xW_{j}^{\tau,k}(\hat{x}^k_j)=0$. Hence one has 
\begin{eqnarray*}\label{u2}
\nabla_x u_{j}^{\tau}(\hat{x}^k_j)-\nabla_x u_{j}(\hat{x}^k_j)=o(1) \ \ \text{as} \ k \to \infty.
\end{eqnarray*}
This implies that 
\begin{eqnarray}
f_{j}(\hat{x}^k_j,{\bf{u}}(\hat{x}^k_j),\nabla u_{j}^{\tau}({\hat{x}^k_j}))-f_{j}({\hat{x}^k_j},{\bf{u}}(\hat{x}^k_j),\nabla u_{j}({\hat{x}^k_j}))=o(1)  \ \ \text{as} \ k \to \infty.
\end{eqnarray}
This, together with (\ref{f1}) and the fact that  $(-\Delta)^s{\phi}_k({\hat{x}^k_j})$ is bounded, yields
\begin{eqnarray}\label{2.1.1}
 &&\!\!\!\!(-\Delta)^s W_{j}^{\tau,k}({\hat{x}^k_j})\\ \nonumber
 &&\!\!\!\!\!\!\!\!=(-\Delta)^s u_{j}^{\tau}({\hat{x}^k_j})-(-\Delta)^s u_{j}(\hat{x}^k_j)-{\epsilon}^k_j(-\Delta)^s{\phi}_k({\hat{x}^k_j})\\ \nonumber
 &&\!\!\!\!\!\!\!\!=f_{j}(({\hat{x}^k_j})^{\tau},u_1^{\tau}({\hat{x}^k_j}),\cdots, u_m^{\tau}({\hat{x}^k_j}),\nabla u_{j}^{\tau}(\hat{x}^k_j))-f_{j}(\hat{x}^k_j,u_1(\hat{x}^k_j),\cdots, u_m(\hat{x}^k_j),\nabla u_{j}({\hat{x}^k_j})) \\ \nonumber
  &&\ \ \ \  \ \ \ \ \ \ \ \ \ \ \ \ \ \ \ \ \ \ \ \ \ \ \ \ \ \ \ \ \ \ \ \ \ \ \ \ \ \ \ \ \ \ \ \ \ \ \ \ \ \ \ \ \ \ \ \ \ \ \ \ \ \ \ \ \ \ \ \ \ \ \ \ \ \ \ \ \ \ \ \  -{\epsilon}^k_j(-\Delta)^s{\phi}_k({\hat{x}^k_j})\\ \nonumber
 &&\!\!\!\!\!\!\!\!\!=f_{j}(({\hat{x}^k_j})^{\tau},u_1^{\tau}(\hat{x}^k_j),u_2^{\tau}({\hat{x}^k_j}),\cdots,u_{j}^{\tau}({\hat{x}^k_j}),\cdots,u_m^{\tau}({\hat{x}^k_j}),\nabla u_{j}^{\tau}({\hat{x}^k_j}))\\ \nonumber
 &&\!\!-f_{j}({\hat{x}^k_j},u_1^{\tau}({\hat{x}^k_j}),u_2^{\tau}({\hat{x}^k_j}),\cdots,u_{j}^{\tau}({\hat{x}^k_j}),\cdots,u_m^{\tau}({\hat{x}^k_j}),\nabla u_{j}^{\tau}({\hat{x}^k_j}))\\ \nonumber
    &&\!\!\!\!\!+f_{j}({\hat{x}^k_j},u_1^{\tau}({\hat{x}^k_j}),u_2^{\tau}({\hat{x}^k_j}),\cdots,u_{j}^{\tau}({\hat{x}^k_j}),\cdots,u_m^{\tau}({\hat{x}^k_j}),\nabla u_{j}^{\tau}({\hat{x}^k_j}))\\ \nonumber
 &&\!\!-f_{j}({\hat{x}^k_j},u_1({\hat{x}^k_j}),u_2^{\tau}({\hat{x}^k_j}),\cdots,u_{j}^{\tau}({\hat{x}^k_j}),\cdots,u_m^{\tau}({\hat{x}^k_j}),\nabla u_{j}^{\tau}({\hat{x}^k_j})) \\ \nonumber
    &&\!\!\!\!\!+\cdots + \\ \nonumber
    &&\!\!\!\!\!+ f_{j}({\hat{x}^k_j},u_1({\hat{x}^k_j}),u_2({\hat{x}^k_j}),\cdots,u_{j}({\hat{x}^k_j}),\cdots,u_m^{\tau}({\hat{x}^k_j}),\nabla u_{j}^{\tau}({\hat{x}^k_j}))\\ \nonumber
    &&\!\!-f_{j}(\hat{x}^k_j,u_1(\hat{x}^k_j),u_2({\hat{x}^k_j}),\cdots,u_{j}({\hat{x}^k_j}),\cdots,u_m({\hat{x}^k_j}),\nabla u_{j}^{\tau}({\hat{x}^k_j}))\\ \nonumber
    &&\!\!\!\!\!+f_{j}(\hat{x}^k_j,u_1(\hat{x}^k_j),u_2({\hat{x}^k_j}),\cdots,u_{j}({\hat{x}^k_j}),\cdots,u_m({\hat{x}^k_j}),\nabla u_{j}^{\tau}({\hat{x}^k_j}))\\ \nonumber
    &&\!\!-f_{j}({\hat{x}^k_j},u_1({\hat{x}^k_j}),u_2({\hat{x}^k_j}),\cdots,u_{j}({\hat{x}^k_j}),\cdots,u_m({\hat{x}^k_j}),\nabla u_{j}({\hat{x}^k_j}))+o(1)\\ \nonumber
 &&\!\!\!\!\!\!\!\!\!\!\geq c_1({\hat{x}^k_j})\mathcal{U}_1^{\tau}({\hat{x}^k_j})+c_2({\hat{x}^k_j})\mathcal{U}_2^{\tau}({\hat{x}^k_j})+\cdots+c_{i}({\hat{x}^k_j})\mathcal{U}_{i}^{\tau}({\hat{x}^k_j})+\cdots+c_m({\hat{x}^k_j})\mathcal{U}_m^{\tau}({\hat{x}^k_j})+o(1), \nonumber
\end{eqnarray}
as $k \to \infty$, where
\begin{eqnarray*}\label{2.22}
c_i(\hat{x}^k_j)\!=\!\frac{{f_j}(\hat{x}^k_j,u_1,\!\cdots\!,u_{i-1},u_i^{\tau},u_{i+1}^{\tau},\! \cdots\!, u_m^{\tau},\nabla u_{j}^{\tau})\!-\!f_{j}(\hat{x}^k_j,u_1,\!\cdots\!,u_{i-1},u_i,u_{i+1}^{\tau},\!\cdots\!,u_m^{\tau},\nabla u_{j}^{\tau})}{u_i^{\tau}(\hat{x}^k_j)-u_i(\hat{x}^k_j)}
\end{eqnarray*}
with $i=1,2,\cdots,m$. 
It follows from \eqref{f2} that $c_i(x)$ is uniformly bounded for each $i=1,2,\cdots,m$. Thus, one has
\begin{eqnarray*}
(-\Delta)^sW_{j}^{\tau,k}(\hat{x}^k_j)&\geq& \sum_{i=1}^m c_i(\hat{x}^k_j)\mathcal{U}_i^{\tau}(\hat{x}^k_j)+o(1)\\
&\geq& \sum_{i=1}^m c_i\mathcal{U}_i^{\tau}(\hat{x}^k_j)+o(1) \ \ \text{as} \ k \to \infty.
\end{eqnarray*}
This completes the proof of the lemma.\\
\end{proof}

Having completed the analysis for the case where $m_j^{\tau}<0$, we now consider the case where $m_j^{\tau}= 0$. To investigate this setting, we employ a parallel analytical framework, adapting the constructions, sequences, and arguments developed above. Let $\tilde{J}^\tau$ be the largest subset of $\{1,2,\cdots,m\}$ such that for any $j\in \tilde{J}^{\tau}$, one has
$m_j^{\tau}= 0$. 

If $\tilde{J}^\tau$ is nonempty, from (\ref{monotonicity1}) and (\ref{monotonicity3.2}), it follows that
for any $j\in \tilde{J}^{\tau}$, there exists a sequence $\{y^k_j\}\subset \mathcal{D}^{\tau}$ satisfying
\begin{eqnarray}\label{2.0.11}
\ \ \ \mathcal{U}_{j}^{\tau}(y^k_j)\rightarrow m_j^{\tau} \ \ \ \mbox{as}\ k\rightarrow \infty.
\end{eqnarray}
Define
\begin{eqnarray*}
\psi_k(x)=\zeta(\frac{x-y^k_j}{\tilde{l}_j}),\ \ \mbox{where}\ \tilde{l}_j=\mbox{dist}(y^k_j,\partial \mathcal{D}^{\tau}).
\end{eqnarray*}
with $\zeta(x)$ as defined in \eqref{zet}. It follows from (\ref{2.0.1}) that there exists a sequence $\{{\eta}^k_j \}$ satisfying ${\eta}^k_j \rightarrow 0$($k \rightarrow \infty $) such that
\begin{eqnarray}\label{2.11}
\mathcal{U}_{j}^{\tau}(y^k_j)-{\eta}^k_j\psi_k(y^k_j)<m_j^{\tau}.
\end{eqnarray}
Accordingly, for any $k\in\mathbb N$, denote by
\begin{eqnarray}\label{W1}
\mathcal{W}_{j}^{\tau,k}(x)=\mathcal{U}_{j}^{\tau}(x)-{\eta}^k_j\psi_k(x).
\end{eqnarray}
Then there exists $\hat{y}^k_j\in B_{\tilde{l}_j}(y^k_j)$ such that
\begin{eqnarray}\label{min1}
\mathcal{W}_{j}^{\tau,k}(\hat{y}^k_j)=\min_{x\in {\mathbb{R}^n}}\mathcal{W}_{j}^{\tau,k}(x).
\end{eqnarray}
Clearly, $\mathcal{W}_{j}^{\tau,k}(\hat{y}^k_j)<0$. Following the same reasoning as in the case $m_j^{\tau}<0$, we derive estimates for $(-\Delta)^s\mathcal{W}_{j}^{\tau,k}(x)$ at the minimum point $\hat{y}^k_j$ of $\mathcal{W}_{j}^{\tau,k}(x)$, and Lemma \ref{l3} and Lemma \ref{l4} hold for $\tilde{J}^{\tau}$ and $\mathcal{W}_{j}^{\tau,k}(x)$ as well.

\subsection{Monotonicity of solutions}
We now establish the monotonicity of solutions to problem \eqref{0.1} in an unbounded domain. 

For convenience, we state Theorem 1.2 again here.

\begin{mthm}
Let $\Omega=\{(x_1,x')|\ 0<x_1< Q, \ x'\in \mathbb{R}^{n-1}\}$ be an unbounded domain in ${{\mathbb{R}^n}}$, where $Q$ is a given positive constant. For each $i=1,2,\cdots,m$, let $u_i\in C^{1,1}({\mathbb{R}^n})\cap {\mathcal{L}}_{2s}$ be  a solution of (\ref{0.1}) in $\Omega$ that is uniformly continuous with respect to $x_1$, independently of the other variables $x_2,x_3,\cdots,x_n$. Assume that each $u_i$ satisfies the exterior monotonicity condition \eqref{monotonicity1} and the asymptotic condition
 \begin{eqnarray}\label{monotonicity3.222}
 \liminf_{x' \to \infty }(\varphi_i(Q,x')-\varphi_i(0,x'))>0,
 \end{eqnarray}
and that each nonlinearity $f_i$ satisfies assumptions (\ref{0.01}), (\ref{f1}), (\ref{f2}) with the additional requirement that $f_i$ is uniformly continuous in its last $n$ variables. Then each $u_i$ is strictly increasing with respect to $x_1$ in $\Omega$.
\end{mthm}
\begin{proof}
The proof is divided into three steps.

{\it{Step 1. Set up.}} Denote
\begin{eqnarray*}
\tilde{\tau}=\sup \{{\tau}|\ {\tau} >0, \mathcal{D}^{\tau}\neq {\emptyset}\}.
\end{eqnarray*}

We claim that $\mathcal{U}_i^{\tau}(x)\geq 0 \ (i=1,2,\cdots,m)$ in $\mathcal{D}^{\tau}$ for $\tau$ sufficiently close to $\tilde{\tau}$, and prove this property by the contradiction argument. Let $\tau<\tilde{\tau}$ sufficiently close to $\tilde{\tau}$, and suppose that $J^\tau$ is the largest subset of $\{1,2,\cdots,m\}$, as defined above, such that for any $j\in J^{\tau}$, one has
$$
\inf_{x\in \overline{\mathcal{D}^{\tau}}}\mathcal{U}_j^{\tau}(x)<0. $$
Thus, \eqref{min} holds. 
It follows from Lemma \ref{l3} and Lemma \ref{l4} that
\begin{eqnarray*}
\frac{CW_{j}^{\tau,k}(\hat{x}^k_j)}{\tilde{d}_1^{2s}}\geq \sum_{i=1}^mc_i\mathcal{U}_i^{\tau}(\hat{x}^k_j)+o(1) \ \ \text{as} \ k\to \infty,
\end{eqnarray*}
where $\tilde{d}_1$ is the width of $\mathcal{D}^{\tau}$ in $x_1-$direction. Thus, one has
\begin{eqnarray*}
\frac{CW_{j}^{\tau,k}(\hat{x}^k_j)}{\tilde{d}_1^{2s}}&\geq& \sum_{i\in J^{\tau} }c_i\mathcal{U}_i^{\tau}(\hat{x}^k_j)+o(1)\\ 
&\geq& \sum_{i\in J^{\tau} }c_iW_{i}^{\tau,k}(\hat{x}^k_i)+o(1) \ \ \text{as} \ k\to \infty,
\end{eqnarray*}
where we have used the fact that $W_{i}^{\tau,k}(\hat{x}^k_i) \leq W_{i}^{\tau,k}(\hat{x}^k_j) \leq\mathcal{U}_i^{\tau}(\hat{x}^k_j)$ for each $i\in J^{\tau}$. 

For any $k\in\mathbb N$, let $j_k\in J^{\tau}$ such that $W_{j_k}^{\tau,k}(\hat{x}^k_{j_k}):=\min\limits_{j\in J^{\tau}}W_{j}^{\tau,k}(\hat{x}^k_j)$. By the finiteness of $J^{\tau}$, after passing to a subsequence, we may assume that $j_k=j_0$ is fixed for all $k\in\mathbb N$. Now take $j=j_0$ in $J^{\tau}$, and one has
\begin{eqnarray*}
\left(\sum_{i\in J^{\tau} }c_i-\frac{C}{\tilde{d}_1^{2s}}\right)W_{j_0}^{\tau,k}(\hat{x}^k_{j_0})+o(1)\leq 0 \ \ \text{as} \ k\to \infty.
\end{eqnarray*}
On the other hand, one sees that $\tilde{d}_1$ is sufficiently small. This leads to a contradiction which implies the claim is true.

Define
\begin{eqnarray*}
\tau_0=\mbox{inf} \ \{\tau>0\ | \ \mathcal{U}_{i}^{\mu}(x)\geq 0, x\in \mathcal{D}^{\mu}, \tau<\mu<\tilde{\tau}, \ i=1,2,\cdots,m\}.
\end{eqnarray*}
Clearly, it holds that $0\leq \tau_0<\tilde{\tau}$ and $\mathcal{U}_{i}^{\tau_0}(x)\geq 0$ in $\mathcal{D}^{\tau_0}$, $i=1,2,\cdots,m$.\\

{\it{Step 2. Proof for $\tau_0=0.$}} Suppose that $\tau_0>0$, we first show that
\begin{eqnarray}\label{str}
\inf_{\mbox{\tiny$\begin{array}{c}
x\in \overline{\mathcal{D}^{\tau_0}}\\
1\leq i \leq m\end{array}$}}\mathcal{U}_i^{\tau_0}(x)>0.
\end{eqnarray}
If \eqref{str} fails, let $\tilde{J}^{\tau_0}$ be the largest subset of $\{1,2,\cdots,m\}$, as defined above, such that for any $j\in \tilde{J}^{\tau_0}$, one has
$$
\inf_{x\in \overline{\mathcal{D}^{\tau_0}}}\mathcal{U}_j^{\tau_0}(x)=0. 
$$
It follows from Lemma \ref{l4} for $\tilde{J}^{\tau_0}$ and $\mathcal{W}_{j}^{\tau_0,k}(\hat{y}^k_j)$ that
 \begin{eqnarray*}
(-\Delta)^s\mathcal{W}_{j}^{\tau_0,k}(\hat{y}^k_j)\geq \sum_{i=1}^m c_i\mathcal{U}_i^{\tau_0}(\hat{y}^k_j)+o(1) \ \ \text{as} \ k\to \infty.
\end{eqnarray*}
Thus, one has
\begin{eqnarray}\label{2.61}
\liminf_{k\rightarrow \infty}(-\Delta)^s\mathcal{W}_{j}^{\tau_0,k}(\hat{y}^k_j)\geq 0.
\end{eqnarray}

On the other hand,
\begin{eqnarray*}\label{2.7.1}
(-\Delta)^s\mathcal{W}_{j}^{\tau_0,k}(\hat{y}^k_j)&=& C_{n,s}P.V.\int_{\mathbb{R}^n}\frac{\mathcal{W}_{j}^{\tau_0,k}(\hat{y}^k_j)-\mathcal{W}_{j}^{\tau_0,k}(y)}{|\hat{y}^k_j-y|^{n+2s}}dy\\ \nonumber
&\leq& C_{n,s}\int_{\mathbb{R}^n\setminus B_{2l_j}(\hat{y}^k_j)}\frac{\mathcal{W}_{j}^{\tau_0,k}(\hat{y}^k_j)-\mathcal{W}_{j}^{\tau_0,k}(y)}{|\hat{y}^k_j-y|^{n+2s}}dy\\ \nonumber
&\leq& C_{n,s}\int_{\mathbb{R}^n\setminus B_{2l_j}(\hat{y}^k_j)}\frac{-\mathcal{U}_{j}^{\tau_0}(y)}{|\hat{y}^k_j-y|^{n+2s}}dy\\ \nonumber
&=& C_{n,s}\int_{\mathbb{R}^n\setminus B_{2l_j}(0)}\frac{-\mathcal{U}_{j}^{\tau_0}(z+\hat{y}^k_j)}{|z|^{n+2s}}dz. \nonumber
\end{eqnarray*}
We claim that for any $z\in \mathbb{R}^n\setminus B_{2l_j+1}(0)$, one has
\begin{eqnarray}\label{limi}
\mathcal{U}_{j}^{\tau_0}(z+\hat{y}^k_j)\rightarrow 0 \ \  \text{as} \ k\rightarrow \infty.
\end{eqnarray}
Suppose that the claim is not true. Then after passing to a subsequence, there exist $z_0\in \mathbb{R}^n\setminus B_{2l_j+1}(0)$ and $\epsilon>0$ such that for any $k$, $\mathcal{U}_{j}^{\tau_0}(z_0+\hat{y}^k_j)>\epsilon>0$. By the Lipschitz continuity of $\mathcal{U}_{j}^{\tau_0}(x)$, one can find $\delta>0$ depending only on the Lipschitz constant and $\epsilon$ such that for any $z\in B_{\delta}(z_0)$, $\mathcal{U}_{j}^{\tau_0}(z+\hat{y}^k_j)>\epsilon/2 $. Therefore, one has
\begin{eqnarray}\label{2.7}
(-\Delta)^s\mathcal{W}_{j}^{\tau_0,k}(\hat{y}^k_j)
&\leq& C_{n,s}\int_{\mathbb{R}^n\setminus B_{2l_j}(0)}\frac{-\mathcal{U}_{j}^{\tau_0}(z+\hat{y}^k_j)}{|z|^{n+2s}}dz\\ \nonumber
&\leq& C_{n,s}\int_{B_{\delta}(z_0)}\frac{-\epsilon/2}{|z|^{n+2s}}dz<0, \nonumber
\end{eqnarray}
which contradicts with \eqref{2.61}. Thus, \eqref{limi} holds, which implies  
\begin{eqnarray*}
\lim\limits_{k \to \infty}(u_{j}^{M\cdot\tau_0}(z+\hat{y}^k_j)-u_{j}(z+\hat{y}^k_j))=0 \ \ \text{ for any} \ z\in(-\infty,-\tau_0)\times\mathbb{R}^{n-1}\text{ and any }M\in\mathbb N.
\end{eqnarray*}
This leads to a contradiction with \eqref{monotonicity1} and \eqref{monotonicity3.2} for some $M \in\mathbb N$ with $M\cdot\tau_0>\tilde{d}_1$. Therefore, \eqref{str} is established.
From the uniform continuity of $\mathcal{U}_i^{\tau}(x)$ with respect to $\tau$, there exists $\epsilon>0$ such that for any $\tau\in(\tau_0-\epsilon, \tau_0)$, one has
\begin{eqnarray}\label{unG1}
\mathcal{U}_i^{\tau}(x)\geq 0 \ \ \mbox{in}\ \tilde{G}.
\end{eqnarray}
where $\tilde{G}=\{(x_1,x')\in \mathbb{R}^n \ | \ 0< x_1 \leq Q-\tau_0-\rho\} \subset \mathcal{D}^{{\tau}_0}$ for some sufficiently small $\rho>0$. 
Moreover, taking into account $\mathcal{U}_i^{{\tau}}(x)\geq 0$ in $\mathbb{R}^n\setminus \mathcal{D}^{{\tau}}$, one has
\begin{eqnarray*}
\mathcal{U}_i^{{\tau}}(x)\geq 0 \ \ \mbox{in}\ \mathbb{R}^n\setminus (\mathcal{D}^{{\tau}}\setminus \tilde{G}) \ \ \text{  for any} \   \tau\in(\tau_0-\epsilon, \tau_0).
\end{eqnarray*}
Note that the width of $\mathcal{D}^{\tau}\setminus \tilde{G}$ in $x_1$ direction is sufficiently small. Carry out the same argument as in Step 1, it holds that
\begin{eqnarray}\label{unG2}
\mathcal{U}_i^{{\tau}}(x) \geq 0 \ \ \mbox{in} \ \mathcal{D}^{{\tau}}\setminus \tilde{G} \ \ \text{  for any} \   \tau\in(\tau_0-\epsilon, \tau_0).
\end{eqnarray}

Combining \eqref{unG1} and \eqref{unG2} yields 
\begin{eqnarray*}
\mathcal{U}_i^{{\tau}}(x) \geq 0 \ \ \mbox{in} \ \mathcal{D}^{{\tau}} \ \ \text{  for any} \   \tau\in(\tau_0-\epsilon, \tau_0).
\end{eqnarray*}
This leads to a contradiction with the definition of $\tau_0$. Thus, one has $\tau_0=0$.\\

{\it Step 3. The positivity of $\mathcal{U}_i^{\tau}(x)$.} 
Furthermore, we show that for any $\tau\in(0,\tilde{\tau})$, one has
\begin{eqnarray}\label{pos2}
\ \ \ \mathcal{U}_i^{\tau}(x)> 0 \ \ \text{for any} \  x\in \mathcal{D}^{\tau},  \ i=1,2,\cdots,m.
\end{eqnarray}
Suppose that \eqref{pos2} is not true, then there exist $\bar{\tau}\in (0,\tilde{\tau})$, $\bar{x}\in \mathcal{D}^{\bar{\tau}}$ and $i_0\in\{1,2,\cdots,m\}$ such that $\mathcal{U}_{i_0}^{\bar{\tau}}(\bar{x})=0.$ This implies that $\nabla u_{{i_0}}^{\bar\tau}({\bar{x}})=\nabla u_{{i_0}}({\bar{x}})$. Thus, it follows from \eqref{0.01} and \eqref{f1} that
 \begin{eqnarray*}
\!\!\!\!(-\Delta)^s \mathcal{U}_{i_0}^{\bar\tau}(\bar{x})\!\!\!&=&\!\!\!f_{i_0}(({\bar{x}})^{\bar\tau},u_1^{\bar\tau}({\bar{x}}),\cdots, u_m^{\bar\tau}({\bar{x}}),\nabla u_{{i_0}}^{\bar\tau}(\bar{x}))-f_{{i_0}}(\bar{x},u_1(\bar{x}),\cdots, u_m(\bar{x}),\nabla u_{{i_0}}({\bar{x}}))\\   \nonumber
 \!\!\!&=&\!\!\!f_{i_0}(({\bar{x}})^{\bar\tau},u_1^{\bar\tau}({\bar{x}}),\cdots, u_m^{\bar\tau}({\bar{x}}),\nabla u_{{i_0}}^{\bar\tau}(\bar{x}))-f_{{i_0}}(\bar{x},u_1^{\bar\tau}({\bar{x}}),\cdots, u_m^{\bar\tau}({\bar{x}}),\nabla u_{{i_0}}^{\bar\tau}(\bar{x}))\\   \nonumber
    &&\!\!+f_{i_0}({\bar{x}},u_1^{\bar\tau}({\bar{x}}),\cdots, u_m^{\bar\tau}({\bar{x}}),\nabla u_{{i_0}}^{\bar\tau}({\bar{x}}))-f_{{i_0}}(\bar{x},u_1(\bar{x}),\cdots, u_m^{\bar\tau}(\bar{x}),\nabla u_{{i_0}}^{\bar\tau}({\bar{x}}))\\
&&\!\!+\cdots + \\ \nonumber
  &&\!\!+f_{{i_0}}(\bar{x},u_1(\bar{x}),\cdots, u_m^{\bar\tau}(\bar{x}),\nabla u_{{i_0}}^{\bar\tau}({\bar{x}}))-f_{{i_0}}(\bar{x},u_1(\bar{x}),\cdots, u_m(\bar{x}),\nabla u_{{i_0}}^{\bar\tau}({\bar{x}}))\\\nonumber
    &&\!\!+f_{{i_0}}(\bar{x},u_1(\bar{x}),\cdots, u_m(\bar{x}),\nabla u_{{i_0}}^{\bar\tau}({\bar{x}}))-f_{{i_0}}(\bar{x},u_1(\bar{x}),\cdots, u_m(\bar{x}),\nabla u_{{i_0}}({\bar{x}}))\\
 &&\!\!\!\!\!\!\!\!\!\! \geq 0.
  \end{eqnarray*}
On the other hand, one has
\begin{eqnarray*}
(-\Delta)^s \mathcal{U}_{i_0}^{\bar\tau}(\bar{x})\!\!\!&=&\!\!\!C_{n,s}P.V.\int_{\mathbb{R}^n}\frac{\mathcal{U}_{i_0}^{\bar\tau}(\bar{x})-\mathcal{U}_{i_0}^{\bar\tau}(y)}{|\bar{x}-y|^{n+2s}}dy\\
\!\!\!&=&\!\!\!C_{n,s}P.V.\int_{\mathbb{R}^n}\frac{-\mathcal{U}_{i_0}^{\bar\tau}(y)}{|\bar{x}-y|^{n+2s}}dy<0.
\end{eqnarray*}
This leads to a contradiction. Hence the proof of the theorem is completed.
\end{proof}

\section{Acknowledgement}
The research of L\"{u} was partially supported by NSFC grants 12401263, 12571225 and Shanghai Frontiers Science Center of Modern Analysis. The research of Zhuo was partially supported by NSFC grant 12571225 and Shanghai Frontiers Science Center of Modern Analysis.

\end{document}